\documentclass{article}
\usepackage[utf8]{inputenc}
\usepackage[T1]{fontenc}
\usepackage{PRIMEarxiv}
\usepackage{amsmath,amssymb,amsthm,mathtools}
\usepackage{microtype}
\usepackage{xcolor}
\usepackage[numbers,sort&compress]{natbib}
\usepackage[hidelinks]{hyperref}
\newtheorem{theorem}{Theorem}[section]
\newtheorem{proposition}[theorem]{Proposition}
\newtheorem{lemma}[theorem]{Lemma}
\newtheorem{corollary}[theorem]{Corollary}
\theoremstyle{definition}
\newtheorem{example}[theorem]{Example}
\theoremstyle{remark}
\newtheorem{remark}[theorem]{Remark}
\newcommand{\R}{\mathbb R}

\newcommand{\one}{\mathbf 1}
\newcommand{\indep}{\mathrel{\perp\!\!\!\perp}}
\DeclareMathOperator{\rank}{rank}
\DeclareMathOperator{\row}{row}
\DeclareMathOperator{\range}{range}
\DeclareMathOperator{\tr}{tr}
\DeclareMathOperator{\spanof}{span}
\DeclareMathOperator{\diag}{diag}
\DeclareMathOperator{\Cov}{Cov}
\title{Green--Stokes and Markov Blankets:\\A Common Boundary Representation Problem}
\author{Xuening Wu\thanks{Email: \href{mailto:xueningwu@gmail.com}{\texttt{xueningwu@gmail.com}}.}\\{\normalfont\normalsize Independent Researcher}\And Shan Yu\\{\normalfont\normalsize Independent Researcher}}
\date{Preprint, December 11, 2026}
\begin{document}
\raggedbottom
\maketitle
\begin{abstract}
Boundary data can serve two different purposes: retaining specified observables and screening statistical dependence between a system and its environment. We ask when a single compressed representation can support both requirements as couplings vary. Motivated by Green--Stokes identities and Markov-blanket descriptions of biological boundaries, we study this question in Gaussian networks with balanced positive weights. For real-irreducible skew port responses, we classify every fixed linear observation that screens uniformly while retaining prescribed boundary quantities, and determine its minimum dimension. Uniform screening can require arbitrarily more dimensions than screening adapted to individual parameter values. A quartic rigidity argument yields a sharp fourth-order certificate. For the zero-aggregate subfamily retaining the global mean, two-sided bounds give an optimal worst-case cross-precision defect of order $\rho^4$ at each fixed positive rank below the screening threshold, even when observations are reoptimized as the uncertainty radius $\rho\to0$. A harmonic-network example shows that adding a boundary constraint can restore transmission. These results provide a tractable first step toward a common mathematical account of physical boundary information and statistical screening.
\end{abstract}

\section{Introduction}
Boundaries play different informational roles in physical and statistical descriptions of systems. Green--Stokes identities recover selected interior integrals from boundary data. A Markov blanket instead separates internal and external variables through conditional independence. In free-energy-principle accounts of biological self-organization, this statistical role is used to describe the boundary between a system and its environment \citep{friston2013}. These roles suggest a common representation question: which boundary quantities must be retained to preserve specified observables while maintaining statistical separation?

We seek one fixed linear observation $LB$ that recovers prescribed quantities $TB$ and satisfies $X\indep E\mid LB$ throughout a family of Gaussian couplings. The questions are feasibility, minimum dimension and the residual coupling unavoidable below that dimension. Green--Stokes identities motivate retention; Gaussian conditional independence defines screening.

Example~\ref{ex:greenstokes} encodes circulation around a square in an explicit $T$ and evaluates its screening rank. We do not assume a complete Stokes family, assert general equivalence of geometric and biological boundaries, or derive free-energy dynamics. Screening is weaker than preserving the full conditional law given $B$, and need not survive additional observations: Example~\ref{ex:response} shows an added constraint creating transmission.

For balanced positive weights with real-irreducible skew response span, we prove that the feasible spaces are the pair means or superspaces of the pair contrasts and global mean. A nonzero symmetric response removes the first branch. The classification yields exact ranks for prescribed observations and a sharp fourth-order certificate in the skew case, using a quartic rigidity argument beyond the classical second-order commutant reduction.

For the zero-aggregate irreducible subfamily with the global mean retained, two-sided bounds quantify the optimal worst-case Schur defect below the screening rank, allowing observations reoptimized at each uncertainty radius. Reducible mean-only classifications and a rank-three construction delimit the exact result. Ideal harmonic constraints provide a force-transfer interpretation.

\paragraph{Relation to established theory.}
Fixed-law Gaussian realization, including prescribed observations, is classical \citep{vp81,vp83}; see Proposition~\ref{prop:pointwise}. Conditional orthogonality and commuting projections are established \citep{caines03,caines07,caines09,hibi22}, as are factorization \citep{vp85}, parameter symmetries \citep{hojsgaard,gehrmann}, reducing and invariant spaces \citep{maehara,aam}, coordination \citep{ran,kempker,kempker09,vs11}, common-feedback feasibility \citep{conte,otsuka97}, and finite parameter-grid and realization tests \citep{conte,lpv}. Our results give an explicit common-map classification and anchored rank/error law through a quartic mechanism for the stated balanced families. Appendix~\ref{sec:equivalence} compares these results with their antecedents. Algebraic conditional-independence models and approximate CI implications provide further antecedents \citep{krs17,dhhm24}; Appendix~\ref{sec:algebraicci} gives the specific comparison.

Section~\ref{sec:setup} gives the model and illustration; Sections~\ref{sec:irreducible}--\ref{sec:reducible} give exact ranks; Section~\ref{sec:quantitative} addresses compression cost, with its physical interpretation in Subsection~\ref{sec:application_summary}. The appendices contain further proofs and literature comparisons.

\section{Balanced Gaussian network model}\label{sec:setup}
Let $n\geq2$ and let $B\in\R^{2n}$ consist of pairs $(B_{i,+},B_{i,-})$, $i=1,\ldots,n$. Define matrices $M,N\in\R^{2n\times n}$ by
\[
 M e_i=\frac{e_{i,+}+e_{i,-}}{\sqrt2},\qquad
 N e_i=\frac{e_{i,+}-e_{i,-}}{\sqrt2}.
\]
Then $[M\ N]$ is orthogonal. Write $\mathcal M=\range M$ and $\mathcal N=\range N$. The observations $M^TB$ and $N^TB$ are normalized pair means and contrasts, respectively. Let $u=\one_n$ and $b=\one_{2n}=\sqrt2Mu$.

Take one scalar side variable $X$ and a vector $E=(E_1,\ldots,E_p)^T$, $p\geq1$. Every side vertex is joined to every boundary vertex; there are no $X$--$E$ edges and no internal boundary edges. All maps and parameters are real; in the uniform problem, $L$ is fixed independently of $z$. Fix $c>0$, $\mu>0$, and real $n\times n$ response matrices $C_1,\ldots,C_p$. For a parameter $z$ in a sufficiently small open ball about zero, set the edge-weight vectors
\begin{equation}\label{eq:ports}
 a(z)=c b+Nz,\qquad d_j(z)=c b+NC_jz\quad (j=1,\ldots,p).
\end{equation}
Here $a$ specifies the $X$--$B$ edges and $d_j$ the $E_j$--$B$ edges. For example, the two $X$ weights in pair $i$ are $c\pm z_i/\sqrt2$. Every port has constant total weight $2c$ on each pair. If
\[
 \|z\|_2<\rho,\qquad
 \rho\max(1,\|C_1\|_2,\ldots,\|C_p\|_2)<\sqrt2c,
\]
all weights are strictly positive. This describes redistribution of a fixed load between paired vertices. The matrices $C_j$ encode coupling of the redistributions across pairs; they are not precision matrices.

Let
\begin{equation}\label{eq:Q}
 Q(z)=\mu I+\sum_{\{v,w\}}w_{vw}(z)(e_v-e_w)(e_v-e_w)^T,
 \qquad (X,B,E)\sim\mathcal N(0,Q(z)^{-1}).
\end{equation}
Thus $Q(z)\succ0$, the Gaussian law is nondegenerate, and $X\indep E\mid B$. In particular, no signed edge, skew precision, or improper massless Gaussian is used. Edges entirely within the $E$ side may be added with arbitrary fixed positive weights: they do not affect the screening criterion below.

Put
\[
 \lambda=\mu+(p+1)c,\qquad A=I+\sum_{j=1}^p C_j.
\]
The relevant precision blocks are
\begin{equation}\label{eq:blocks}
 Q_{XB}=-a(z)^T,\quad Q_{BE}=-[d_1(z)\ \cdots\ d_p(z)],\quad
 Q_{BB}=\lambda I_{2n}+\diag(NAz).
\end{equation}
For every $v\in\R^n$, direct calculation on each pair gives
\begin{equation}\label{eq:balance}
 M^T\diag(Nv)M=N^T\diag(Nv)N=0,\qquad
 M^T\diag(Nv)N=\frac{\diag(v)}{\sqrt2}.
\end{equation}
These identities, rather than a generic assertion about symmetry, are the balance assumptions used in the proofs.

For a prescribed real matrix $T$ with $2n$ columns, define
\begin{equation}\label{eq:opt}
 r_{\rm unif}(T)=\min\{\rank L:\row T\subseteq\row L,
 \ X\indep E\mid LB\text{ for every }z\}.
\end{equation}
Since $B$ has full support, the row-space inclusion is equivalent to recovering $TB$ from $LB$. Identify row spaces with their transposes when treating them as subspaces of $\R^{2n}$.

\begin{lemma}[Conditional precision criterion]\label{lem:schur}
Let $Z$ have orthonormal columns spanning $\ker L$. If this kernel is nonzero, then
\begin{equation}\label{eq:schur}
 X\indep E\mid LB
 \quad\Longleftrightarrow\quad
 a(z)^TZ\bigl(Z^TQ_{BB}(z)Z\bigr)^{-1}Z^Td_j(z)=0
 \quad\text{for all }j.
\end{equation}
For $\ker L=0$ the condition is vacuous.
\end{lemma}
\begin{proof}
On a fiber $LB=y$, write $B=b_0(y)+Z\eta$. The conditional precision of $(X,E,\eta)$ is the restriction of $Q$ to these coordinates. Its $X,E$ block is initially zero. Integrating out $\eta$ creates cross precision
\[
 -Q_{XB}Z(Z^TQ_{BB}Z)^{-1}Z^TQ_{BE}.
\]
The resulting precision is positive definite. A jointly Gaussian pair is independent precisely when its cross precision block is zero, proving the claim. Conditional means do not affect this zero criterion. The inverse in this calculation is the covariance of the residual boundary coordinates $\eta$ conditional on $X,E,LB$, not on $LB$ alone.
\end{proof}

For later use, put $J_{ij}=e_ie_j^T-e_je_i^T$ for $i<j$, and
\[
 \mathcal F=\mathcal N\oplus\spanof\{b\},\qquad \dim\mathcal F=n+1.
\]
Write $g_{L,j}(z)$ for the scalar on the right of \eqref{eq:schur}, and $g_L=(g_{L,1},\ldots,g_{L,p})\in\R^{1\times p}$. For zero residual dimension these are zero. Positivity makes them analytic near zero. A zero $k$-jet means that their values and all parameter derivatives through total order $k$ vanish at zero; the order bound does not bound the number of derivatives.

\paragraph{A four-boundary illustration.}
Interpret $Q(z)$ as spring stiffness and $LB$ as fixed collective displacements. Eliminating the free boundary coordinates gives side stiffness $S_L$; its inverse is the static susceptibility. Zero cross response is equivalent to Gaussian screening (Appendix~\ref{sec:application}).

\begin{example}[A four-boundary response in closed form]\label{ex:response}
Take $n=2$, $p=1$, $C_1=J=\left(\begin{smallmatrix}0&1\\-1&0\end{smallmatrix}\right)$, $\lambda=\mu+2c$, and $\kappa=\mu+4c$. Fix both pair means. The effective side stiffness is $(\kappa-\|z\|^2/\lambda)I_2$, so the cross susceptibility is zero. Add a constraint fixing the first contrast. Only the second contrast remains free, and the effective stiffness becomes
\[
 S_L(z)=
 \begin{pmatrix}
 \kappa-z_2^2/\lambda&z_1z_2/\lambda\\
 z_1z_2/\lambda&\kappa-z_1^2/\lambda
 \end{pmatrix}.
\]
Its determinant is $\kappa(\kappa-\|z\|^2/\lambda)>0$, and
\begin{equation}\label{eq:explicitresponse}
 (\chi_L)_{XE}=-\frac{z_1z_2}{\kappa(\lambda\kappa-z_1^2-z_2^2)}.
\end{equation}
Thus an extra hard constraint can create static transmission that was absent before. Fixing the remaining contrast removes it again. All weights remain positive on the stipulated ball. This is an exact calculation, not a simulated response curve.
\end{example}

\begin{example}[Green--Stokes data and the prescribed map $T$]\label{ex:greenstokes}
Let $\Omega=[0,1]^2$ have counterclockwise boundary orientation. For a $C^1$ one-form $\omega=f\,dx+h\,dy$ on a neighbourhood of $\Omega$, order four edge integrals as
\[
 B=\begin{pmatrix}
 \int_0^1 f(x,0)\,dx\\ \int_0^1 f(x,1)\,dx\\
 \int_0^1 h(1,y)\,dy\\ \int_0^1 h(0,y)\,dy
 \end{pmatrix}
 =\begin{pmatrix}B_{1,+}\\B_{1,-}\\B_{2,+}\\B_{2,-}\end{pmatrix}.
\]
Both horizontal edges are referenced in the positive $x$ direction and both vertical edges in the positive $y$ direction. Thus Green's theorem gives
\begin{equation}\label{eq:greencirculation}
 \int_\Omega(\partial_xh-\partial_yf)\,dx\,dy
 =\int_{\partial\Omega}\omega
 =T_{\rm circ}B,\qquad T_{\rm circ}=(1,-1,1,-1).
\end{equation}
Equivalently, triangulate the square by a diagonal: summing the two oriented face coboundaries cancels the diagonal integral and leaves this boundary row. This is the standard cochain form of Stokes' identity \citep[Section 3.6, equation (3.6.1) and Remark 3.6.6]{hirani03}.

There is no hidden linear constraint on these four coordinates. Every $\beta\in\R^4$ is realized by the smooth affine one-form
\[
 \omega_\beta=[\beta_1+(\beta_2-\beta_1)y]\,dx
             +[\beta_4+(\beta_3-\beta_4)x]\,dy.
\]
Now give $(X,B,E)$ exactly the Gaussian law of \eqref{eq:Q}, with $n=2$, $p=1$, $C_1=J_{12}$, $c,\mu>0$, and $\|z\|<\rho<\sqrt2c$. All edge weights are positive, $Q\succ0$, and $J_{12}$ is real irreducible: it has no real invariant line. The random form $\omega_B$ realizes this full-support boundary law samplewise. Here $z$ changes the law, not the square or $T_{\rm circ}$. The four geometric edges index four vertices of the statistical graph; their geometric incidence is not its adjacency. The side variables $X,E$ are not identified with the integrated curl. This is a specified Gaussian model of edge data, not a continuum field law derived from Green's theorem.

In the paired coordinates of Section~\ref{sec:setup},
\[
 T_{\rm circ}M=0,\qquad T_{\rm circ}N=\sqrt2(1,1).
\]
Therefore the existing rank formula \eqref{eq:mainrank} gives
\begin{equation}\label{eq:greenrank}
 r_{\rm unif}(T_{\rm circ})
 =2+\rank\begin{pmatrix}1&1\\0&0\end{pmatrix}=3.
\end{equation}
The observation $L_*B$, with $L_*=\left(\begin{smallmatrix}N^T\\b^T\end{smallmatrix}\right)$, attains this minimum. It retains both contrasts and the global sum, has row space $\mathcal F$, and recovers the circulation as $\sqrt2u^TN^TB$. Thus one scalar suffices to retain the geometric integral alone, while three are necessary and sufficient to retain it and screen uniformly in this model.

The choice of the extra observations matters. Pair means $M^TB$ alone screen at rank two but lose the circulation. Appending $T_{\rm circ}B$ to them gives rank three, yet leaves residual space $N\spanof\{v\}$ with $v=(1,-1)^T/\sqrt2$. Since its restricted precision is $\lambda=\mu+2c$, Lemma~\ref{lem:schur} gives
\[
 g_L(z)=\frac{(z^Tv)(v^TJ_{12}z)}{\lambda}
       =\frac{z_1^2-z_2^2}{2\lambda},
\]
which is nonzero at $z=(t,0)$ for $0<|t|<\rho$. If both pair means and circulation must be retained, take $T_{\rm both}=\left(\begin{smallmatrix}M^T\\T_{\rm circ}\end{smallmatrix}\right)$. Its mean block contains $I_2$ and its contrast block is nonzero, so \eqref{eq:mainrank} gives $r_{\rm unif}(T_{\rm both})=2+2=4$.

These are substitutions into the existing classification, not a new theorem. Only the total circulation is prescribed, not a complete family of Stokes observables. The nonzero aggregate response $C_1=J_{12}$ also places this example outside Theorem~\ref{thm:minimax}. Reversing an edge convention requires transforming the statistical law and all observation maps consistently; it does not change these ranks.
\end{example}

Figure~\ref{fig:commonboundary} summarizes the geometric data, statistical graph and observation choices in Example~\ref{ex:greenstokes}.

\begin{figure}[tp]
\centering
\begingroup
\definecolor{boundaryblue}{RGB}{24,82,124}
\definecolor{boundaryorange}{RGB}{174,76,20}
\definecolor{boundarygray}{RGB}{105,112,119}
\setlength{\unitlength}{1pt}
\begin{minipage}[t]{0.48\linewidth}
\centering
{\normalsize\bfseries A\quad Geometric boundary data}\par
\vspace{5pt}
\begin{picture}(220,184)
\linethickness{0.9pt}
\color{boundaryblue}
\put(64,48){\line(1,0){92}}
\qbezier(151,50)(153.5,49)(156,48)
\qbezier(151,46)(153.5,47)(156,48)
\put(64,140){\line(1,0){92}}
\qbezier(151,142)(153.5,141)(156,140)
\qbezier(151,138)(153.5,139)(156,140)
\put(64,48){\line(0,1){92}}
\qbezier(62,135)(63,137.5)(64,140)
\qbezier(66,135)(65,137.5)(64,140)
\put(156,48){\line(0,1){92}}
\qbezier(154,135)(155,137.5)(156,140)
\qbezier(158,135)(157,137.5)(156,140)
\put(110,155){\makebox(0,0){$B_{1,-}$}}
\put(110,34){\makebox(0,0){$B_{1,+}$}}
\put(39,94){\makebox(0,0){$B_{2,-}$}}
\put(181,94){\makebox(0,0){$B_{2,+}$}}
\color{boundaryorange}
\put(83,67){\line(1,0){54}}
\qbezier(132,69)(134.5,68)(137,67)
\qbezier(132,65)(134.5,66)(137,67)
\put(137,67){\line(0,1){54}}
\qbezier(135,116)(136,118.5)(137,121)
\qbezier(139,116)(138,118.5)(137,121)
\put(137,121){\line(-1,0){54}}
\qbezier(88,119)(85.5,120)(83,121)
\qbezier(88,123)(85.5,122)(83,121)
\put(83,121){\line(0,-1){54}}
\qbezier(85,72)(84,69.5)(83,67)
\qbezier(81,72)(82,69.5)(83,67)
\color{black}
\put(110,94){\makebox(0,0){$\Omega$}}
\put(110,174){\makebox(0,0){\normalsize Unit square}}
\put(110,15){\makebox(0,0){\normalsize\color{boundaryblue}Outer: reference directions}}
\put(110,2){\makebox(0,0){\normalsize\color{boundaryorange}Inner: positive circulation (CCW)}}
\end{picture}\par
\vspace{3pt}
{\normalsize $T_{\rm circ}=(1,-1,1,-1)$}\par
\vspace{3pt}
{\normalsize $\displaystyle\int_\Omega d\omega=T_{\rm circ}B$}
\end{minipage}\hfill
\begin{minipage}[t]{0.48\linewidth}
\centering
{\normalsize\bfseries B\quad Statistical boundary}\par
\vspace{5pt}
\begin{picture}(220,184)
\linethickness{0.65pt}
\color{boundarygray}
\qbezier(16,94)(63,126)(110,158)
\qbezier(16,94)(63,105)(110,116)
\qbezier(16,94)(63,84)(110,74)
\qbezier(16,94)(63,63)(110,32)
\qbezier(110,158)(157,126)(204,94)
\qbezier(110,116)(157,105)(204,94)
\qbezier(110,74)(157,84)(204,94)
\qbezier(110,32)(157,63)(204,94)
\color{black}\setlength{\fboxsep}{2pt}\setlength{\fboxrule}{0.7pt}
\put(16,94){\makebox(0,0){\fcolorbox{boundaryorange}{white}{\makebox[18pt]{\rule[-4pt]{0pt}{14pt}$X$}}}}
\put(204,94){\makebox(0,0){\fcolorbox{boundaryorange}{white}{\makebox[18pt]{\rule[-4pt]{0pt}{14pt}$E$}}}}
\put(110,158){\makebox(0,0){\fcolorbox{boundaryblue}{white}{\makebox[26pt]{\rule[-4pt]{0pt}{14pt}$B_{1,+}$}}}}
\put(110,116){\makebox(0,0){\fcolorbox{boundaryblue}{white}{\makebox[26pt]{\rule[-4pt]{0pt}{14pt}$B_{1,-}$}}}}
\put(110,74){\makebox(0,0){\fcolorbox{boundaryblue}{white}{\makebox[26pt]{\rule[-4pt]{0pt}{14pt}$B_{2,+}$}}}}
\put(110,32){\makebox(0,0){\fcolorbox{boundaryblue}{white}{\makebox[26pt]{\rule[-4pt]{0pt}{14pt}$B_{2,-}$}}}}
\put(110,2){\makebox(0,0){\normalsize Positive weights; no $X$--$E$ edge}}
\end{picture}\par
\vspace{3pt}
{\normalsize $X\indep E\mid B$}\par
\vspace{3pt}
{\normalsize Same data; specified Gaussian law}
\end{minipage}
\par\vspace{13pt}
{\normalsize\bfseries C\quad One representation: retention, screening and dimension}\par
\vspace{6pt}
\renewcommand{\arraystretch}{1.28}
\setlength{\tabcolsep}{9pt}
{\normalsize
\begin{tabular}{@{}lccc@{}}
\hline
Observation & Dimension & \shortstack{Retains\\circulation} & \shortstack{Screens\\uniformly}\\
\hline
$T_{\rm circ}B$ & 1 & Yes & No\\
$M^TB$ & 2 & No & Yes\\
\color{boundaryblue}$\begin{pmatrix}N^TB\\b^TB\end{pmatrix}$
& \color{boundaryblue}\textbf{3}
& \color{boundaryblue}\textbf{Yes}
& \color{boundaryblue}\textbf{Yes}\\
$\begin{pmatrix}M^TB\\T_{\rm circ}B\end{pmatrix}$
& 3 & Yes & No\\
$B$ & 4 & Yes & Yes\\
\hline
\end{tabular}}\par
\vspace{6pt}
{\normalsize Minimum dimension for both requirements: \textbf{3}.}\par
{\normalsize If both pair means must also be retained, the minimum is \textbf{4}.}
\endgroup
\caption{Two boundary roles on the same data in Example~\ref{ex:greenstokes}.
(A) The signed edge integrals recover total circulation.
(B) The four edge coordinates index four vertices of a separately specified Gaussian graph; geometric incidence is not statistical adjacency.
(C) Screening means $X\indep E\mid LB$ for every admissible $z$ in this model.
The highlighted observation attains the minimum rank while retaining circulation.
Appending circulation to the pair means has the same rank but fails uniform screening.
These are consequences of Theorem~\ref{thm:irreducible}, not a general equivalence of geometric and statistical boundaries.}
\label{fig:commonboundary}
\end{figure}

\paragraph{How the assumptions enter.}
Positive weights and grounding ensure positive precision and analytic Schur inverses. Pair balance gives \eqref{eq:balance}; an open parameter ball permits coefficient comparison. Connected response support suffices for quartic rigidity, while complete classification requires real irreducibility. Connected elementary-exchange trees satisfy the stronger condition. The quantitative bounds additionally require zero aggregate response and a prescribed global mean.

\section{Irreducibility and the complete classification}\label{sec:irreducible}
The relevant intrinsic condition is real irreducibility of the skew response span. A classical commutant argument controls the contrast block, but the coordinatewise precision requires an additional fourth-order argument in the original paired coordinates.

Let $\mathcal S=\spanof_{\R}\{C_1,\ldots,C_p\}\cap\mathfrak{so}(n)$. Say that $\mathcal S$ is \emph{real irreducible} if the only real subspaces invariant under every $S\in\mathcal S$ are $\{0\}$ and $\R^n$. We use the hypothesis
\begin{equation}\label{eq:irreducible}
 \mathcal S\text{ is real irreducible on }\R^n,\qquad n\geq2.
\end{equation}
For an all-skew family this simply means that the actual responses have no common nontrivial real invariant subspace.

\begin{lemma}[Classical symmetric-commutant test]\label{lem:irredtest}
Condition~\eqref{eq:irreducible} is equivalent to
\[
 \{D\in\R^{n\times n}:D=D^T,\ DS=SD\ (S\in\mathcal S)\}=\R I.
\]
Consequently it can be checked by a finite system of linear equations, after computing a basis of $\mathcal S$.
\end{lemma}
\begin{proof}
Every eigenspace of a symmetric commuting matrix is invariant, so irreducibility forces that matrix to be scalar. Conversely, a common invariant subspace for skew matrices has invariant orthogonal complement: if $x$ is in the complement and $y$ in the subspace, then $\langle Sx,y\rangle=-\langle x,Sy\rangle=0$. Its orthogonal projector therefore commutes with every $S$ and is nonscalar for a nontrivial proper subspace.
\end{proof}
This is the classical symmetric-commutant test from simultaneous block-diagonalization theory \citep[Section 3, especially Lemma 3.7 and Remark 3.10 of the author report]{maehara}. The full real commutant need not be scalar.

\paragraph{Checking the hypothesis.}
First solve $\sum_j t_j(C_j+C_j^T)=0$ and take a basis $S_1,\ldots,S_d$ of the resulting skew combinations. This computes $\mathcal S$, rather than the generally different span of the individual skew parts. Next solve $DS_\ell-S_\ell D=0$ for symmetric trace-zero $D$. By Lemma~\ref{lem:irredtest}, irreducibility holds exactly when the kernel is trivial. Rational data permit exact elimination; numerical singular values require a declared tolerance and do not certify exact irreducibility for uncertain inputs.

\begin{lemma}[Fourth-order rigidity with connected support]\label{lem:quarticrigidity}
Suppose $C_j^T=-C_j$, put $K=\sum_j C_j$, $A=I+K$, and assume that the graph with edge $\{i,j\}$ whenever some $(C_\ell)_{ij}\ne0$ is connected. Let $W=W^T\succeq0$ and $Wu=0$. If
\begin{equation}\label{eq:quarticrigidity}
 q_{C_j}(v)=v^T\diag(Av)W\diag(Av)C_jv=0
 \quad\text{for every }v\in\R^n\text{ and every }j,
\end{equation}
then $W=0$. Idempotence of $W$ is not needed.
\end{lemma}
\begin{proof}
Linearity in the last response, with $A$ held fixed, gives $q_K=0$. We first show that $W$ vanishes on every coordinate incident to a nonzero entry of $K$. Let $\xi\sim\mathcal N(0,I_n)$ be an auxiliary variable used only to integrate a polynomial exactly. Set
\[
 s=\xi\mathbin\circ\xi,\qquad t=\xi\mathbin\circ K\xi,
 \qquad r=K\xi\mathbin\circ K\xi,
 \qquad d_i=\sum_jK_{ij}^2,
\]
where $\circ$ is coordinatewise multiplication. Then $q_K(\xi)=(s+t)^TW(t+r)$. The elementary fourth-moment identity
\[
 \mathbb E[\xi_i\xi_j\xi_k\xi_l]
 =\delta_{ij}\delta_{kl}+\delta_{ik}\delta_{jl}+\delta_{il}\delta_{jk}
\]
follows from independence, $\mathbb E\xi_i^2=1$ and $\mathbb E\xi_i^4=3$. The last equality follows by integration by parts for the one-dimensional normal density. Expanding the four terms gives
\begin{align*}
 \mathbb E[s^TWt]&=0,&\mathbb E[t^TWr]&=0,\\
 \mathbb E[s^TWr]&=u^TWd+2\sum_{i,j}W_{ij}K_{ij}^2,
 &\mathbb E[t^TWt]&=\sum_iW_{ii}d_i-\sum_{i,j}W_{ij}K_{ij}^2.
\end{align*}
For the second zero, the contraction is $2\sum_{i,j}W_{ij}K_{ji}(KK^T)_{ij}$; the factors other than $K_{ji}$ are symmetric in $i,j$. Since $Wu=0$, it follows that
\begin{equation}\label{eq:momentidentity}
 0=\mathbb E q_K(\xi)
 =\sum_{i<j}K_{ij}^2(e_i+e_j)^TW(e_i+e_j).
\end{equation}
Every summand is nonnegative. Thus $W(e_i+e_j)=0$ whenever $K_{ij}\ne0$. Evaluating the original polynomial at $e_i$ now gives
\[
 0=q_K(e_i)=\sum_jW_{ij}K_{ji}^2=-W_{ii}d_i.
\]
Hence $We_i=0$ for $d_i>0$, using positive semidefiniteness once more.

Let $I_0=\{i:d_i=0\}$. The only possibly nonzero rows and columns of $W$ lie in $I_0$, and $(Av)_i=v_i$ there. For each actual response $C$ the polynomial reduces to
\[
 q_C(v)=\sum_{a,b\in I_0}W_{ab}v_a^2v_b\sum_k C_{bk}v_k.
\]
If $i,j\in I_0$ and $C_{ij}\ne0$, the coefficients of $v_i^3v_j$ and $v_j^3v_i$ give $W_{ii}=W_{ij}=W_{jj}$. Positivity then gives $W(e_i-e_j)=0$. If $i\in I_0$, $j\notin I_0$, and $C_{ij}\ne0$, the coefficient of $v_i^3v_j$ is $W_{ii}C_{ij}$, so $We_i=0=We_j$. If both indices lie outside $I_0$, both columns already vanish. Therefore the columns agree along every edge of the union support graph. Connectivity makes all columns equal, and $Wu=0$ makes their common value zero.

The normal integral in this proof is an exact algebraic contraction, not sampling or a numerical experiment. Neither the integrand nor each individual $q_{C_j}$ is asserted to be nonnegative.
\end{proof}

\begin{remark}[Two checks on the quartic argument]
The anchor $Wu=0$ cannot be omitted. If $C_1=J_{12}$, $C_2=-J_{12}$ and $W=uu^T/2$, then $A=I$ and $q_{C_j}(v)=(v^Tv)(v^TC_jv)/2=0$, although $W\ne0$. Nor is the single averaged condition \eqref{eq:momentidentity} sufficient by itself. With $K=C_1=J_{12}$ and $W=I-uu^T/2$, the polynomial is
\[
 q_K(v)=-\tfrac12(v_1^4+v_2^4)+3v_1^2v_2^2.
\]
Its standard normal mean is zero but $q_K(e_1)=-1/2$. The proof needs both the nonnegative sum obtained after averaging and the separate polynomial evaluations and coefficients.
\end{remark}

\enlargethispage{2\baselineskip}
\begin{theorem}[Complete classification and exact ranks]\label{thm:irreducible}
Assume \eqref{eq:irreducible}. Then:
\begin{enumerate}
\item If every $C_j$ is skew-symmetric, $L$ screens uniformly exactly when
\[
 \row L=\mathcal M\quad\text{or}\quad\row L\supseteq\mathcal F.
\]
For every prescribed $T$,
\begin{equation}\label{eq:mainrank}
 r_{\rm unif}(T)=
 \begin{cases}
 n,&TN=0,\\
 n+\rank\begin{pmatrix}u^T\\TM\end{pmatrix},&TN\ne0.
 \end{cases}
\end{equation}
Vanishing of the four-jet of $g_L$ is necessary and sufficient, and four is the smallest such order for every family in this class.
\item If some $C_j+C_j^T\ne0$, the feasible row spaces are exactly the superspaces of $\mathcal F$, and
\begin{equation}\label{eq:mainmixedrank}
 r_{\rm unif}(T)=n+\rank\begin{pmatrix}u^T\\TM\end{pmatrix}.
\end{equation}
The corresponding necessary and sufficient jet order is two and is sharp for every family in this class.
\end{enumerate}
Moreover, for an all-skew family with $n\geq2$, real irreducibility is \emph{equivalent} to the stated complete two-branch classification. Necessity of the irreducible-skew-span hypothesis is not claimed for mixed families.
\end{theorem}
\begin{proof}
Let $P$ project orthogonally onto $\ker L$. The constant coefficient is $c^2b^TPb/\lambda$, so its vanishing gives $Pb=0$. Both projected ports then start linearly in $z$. Their second-order equations are $DC_j+C_j^TD=0$, where $D=N^TPN$ is symmetric. They hold for every linear combination of the actual responses, hence imply $DS=SD$ for $S\in\mathcal S$. Lemma~\ref{lem:irredtest} gives $D=\alpha I$. In mean/contrast blocks write
\[
 P=\begin{pmatrix}W&V\\V^T&\alpha I\end{pmatrix}.
\]
Since $P$ is an orthogonal projector, $0\leq\alpha\leq1$ and $V^TV=\alpha(1-\alpha)I$. Also $V^Tu=0$. The latter gives $\rank V\leq n-1$, which rules out $0<\alpha<1$. Therefore $\alpha\in\{0,1\}$ and $V=0$.

If some response is non-skew, the second-order equation $\alpha(C_j+C_j^T)=0$ forces $\alpha=0$. Then $PN=0$, so $\row L\supseteq\mathcal F$. Conversely, such spaces observe every port and screen exactly. This proves two-jet sufficiency. For sharpness, $L=b^T$ passes orders zero and one but has quadratic term $z^TC_jz/\lambda$, nonzero for some $j$. No condition on the aggregate $A$ is needed for this branch.

If every response is skew, $\alpha=0$ again gives the port-annihilating branch. For $\alpha=1$, eliminating the residual mean coordinates gives contrast precision $\lambda I-\diag(Az)W\diag(Az)/(2\lambda)$. Its inverse expansion has fourth-order Schur term $q_{C_j}(z)/(2\lambda^3)$. Thus the fourth-order equations are \eqref{eq:quarticrigidity}, with $W=W^T=W^2$ and $Wu=0$. Real irreducibility implies connected union support: a disconnected coordinate component would be a common invariant subspace. Lemma~\ref{lem:quarticrigidity} gives $W=0$ and hence $\row L=\mathcal M$. Conversely, observing $\mathcal M$ leaves contrast precision $\lambda I$ and cross terms $z^TC_jz/\lambda=0$; observing a superspace of $\mathcal F$ kills all ports. For the ranks, $TN=0$ is exactly $\row T\subseteq\mathcal M$. Otherwise only the second branch is available, whose minimum is $\mathcal F+\row T$. In $[M\ N]$ coordinates it contains all $n$ contrast dimensions and the mean span generated by $u$ and the rows of $TM$. This proves both rank formulas. The map $L=b^T$ has $W=I-uu^T/n\ne0$, passes every jet through order three, and cannot pass the fourth-order conditions by the lemma. Thus four is sharp for every family in this class.

For necessity in the all-skew case, suppose $U$ is a nonzero proper common invariant real subspace. Its orthogonal projector $R_U$ commutes with all $C_j$, by skew-symmetry. Take
\[
 \row L=\mathcal M\oplus N(U^\perp).
\]
Its residual space is $NU$, with restricted precision $\lambda I_U$, regardless of $A$. The Schur scalar is $z^TR_UC_jz/\lambda=0$ because $R_UC_j$ is skew-symmetric. This row space strictly contains $\mathcal M$ but does not contain all contrasts, so it is neither allowed branch. The dichotomy therefore fails whenever the responses are reducible.
\end{proof}

\paragraph{Two roles of the global mean.}
Exact screening forces $Pb=0$ through the constant term $c^2b^TPb/\lambda$; the global mean is therefore retained without being prescribed in Theorem~\ref{thm:irreducible}. Section~\ref{sec:quantitative} instead imposes $Pb=0$ on every approximate competitor: small error alone does not force it. In the harmonic interpretation this anchor fixes the total boundary displacement.

Lemma~\ref{lem:quarticrigidity} eliminates hidden mean directions in the original paired coordinates. Its equations are linear in the actual response span; replacing that span by its Lie closure would require an unproved closure under brackets.

Appendix~\ref{sec:exchange} gives connected exchange families, a quaternionic example, the uniform--pointwise rank gap, and checks on essential assumptions.

\section{Reducible responses: restricted classification and exact ranks}\label{sec:reducible}
All $C_j$ in this section are skew-symmetric, with the model and positive parameter ball of Section~\ref{sec:setup}. We classify mean-only observations for arbitrary response families and then obtain an unrestricted optimum for one reducible star family. Reducibility need not imply disconnected coordinate support.

\subsection{The exact positive-semidefinite quartic kernel}
Let $G$ be the union support graph of the actual responses, with coordinate components $I_1,\ldots,I_k$. Each $C_j$ is block diagonal on this partition. Put $K=\sum_jC_j$, as before, and define
\begin{equation}\label{eq:zeroaggregate}
 \mathcal Z=\{a:K_{I_aI_a}=0\},\qquad k_0=|\mathcal Z|,\qquad
 H_0=\spanof\{\one_{I_a}:a\in\mathcal Z\},\qquad H=H_0\cap u^\perp.
\end{equation}
Here $\one_{I_a}\in\R^n$ is the component indicator. The equality defining $\mathcal Z$ is equality of an entire matrix block to zero, not the existence of a null vector. Individual responses on such a component need not vanish; their sum may cancel. An isolated coordinate is included in $\mathcal Z$.

\begin{theorem}[Exact quartic kernel without connectivity]\label{thm:quartickernel}
For $W=W^T\succeq0$ with $Wu=0$, the following are equivalent:
\begin{enumerate}
 \item $q_{C_j}(v)=0$ for every $v,j$, with $q_C$ defined in \eqref{eq:quarticrigidity} and the actual $A=I+K$ held fixed.
 \item $\range W\subseteq H$.
\end{enumerate}
Furthermore, condition 2 implies the stronger vector identities
\begin{equation}\label{eq:vectorannihilation}
 W\diag(Av)C_jv=0\qquad(v\in\R^n, j=1,\ldots,p).
\end{equation}
\end{theorem}
\begin{proof}
The proof of Lemma~\ref{lem:quarticrigidity}, up to its final use of connectivity, proves two facts: $We_i=0$ whenever $d_i=\sum_jK_{ij}^2>0$, and $We_i=We_j$ on every edge of $G$. For clarity, the second fact follows by comparing the coefficients of $v_i^3v_j$ and $v_j^3v_i$ after the first fact has restricted the support of $W$ to $\{d_i=0\}$. Positive semidefiniteness converts equality of the relevant diagonal and off-diagonal entries into equality of columns. These steps require no connectedness assumption.

Consequently all columns of $W$ agree within each $I_a$. If $K_{I_aI_a}\ne0$, one of those columns has already been proved zero, and therefore every column on that component is zero. Symmetry gives the same assertion for rows. Every column of $W$ is thus constant on each remaining component and zero elsewhere, so $\range W\subseteq H_0$. Symmetry and $Wu=0$ also give $\range W\subseteq u^\perp$, proving condition 2.

Conversely, suppose $\range W\subseteq H$. For any $a\in\mathcal Z$, $(Av)_{I_a}=v_{I_a}$ and
\[
 \one_{I_a}^T\diag(Av)C_jv
 =v_{I_a}^T(C_j)_{I_aI_a}v_{I_a}=0.
\]
Thus $\diag(Av)C_jv\perp H_0$. Since $W$ is symmetric with range contained in $H_0$, it annihilates that vector. This proves \eqref{eq:vectorannihilation} and then condition 1.
\end{proof}

For connected $G$, $H=0$, recovering Lemma~\ref{lem:quarticrigidity}; otherwise the theorem identifies the surviving kernel.

\subsection{Classification of mean-only observations}
Restrict to $\row L\subseteq\mathcal M$, so $L=RM^T$ after removing redundant rows. Let $U=\ker R$ and $W=P_U$. Then
\[
 \ker L=MU\oplus\mathcal N,\qquad
 P_{\ker L}=\begin{pmatrix}W&0\\0&I\end{pmatrix}_{[M\ N]}.
\]

\begin{theorem}[Complete mean-only classification]\label{thm:meanonly}
For any skew response family, $L=RM^T$ screens uniformly if and only if
\begin{equation}\label{eq:meanonlycondition}
 \ker R\subseteq H.
\end{equation}
Within this observation class, vanishing of the Taylor coefficients of $g_L$ through total order four is necessary and sufficient. Four is a uniform sufficient order here; no claim of sharpness for every reducible family is made.
\end{theorem}
\begin{proof}
The constant term of every Schur scalar is $c^2 b^TPb/\lambda$, so it vanishes precisely when $Pb=0$, or $Wu=0$. Once this holds, the projected ports contain only their contrast terms. If $V$ is an orthonormal basis of $U$, the residual precision in coordinates $(MV,N)$ is
\[
 \begin{pmatrix}
  \lambda I_U&V^T\diag(Az)/\sqrt2\\
  \diag(Az)V/\sqrt2&\lambda I
 \end{pmatrix}.
\]
Eliminating the unforced mean coordinates gives
\begin{equation}\label{eq:meanonlyschur}
 g_{L,j}(z)=z^T H_z^{-1}C_jz,\qquad
 H_z=\lambda I-\frac{1}{2\lambda}\diag(Az)W\diag(Az)\succ0.
\end{equation}
For $U=0$ the subtracted term is zero. The second-order coefficient vanishes by skew-symmetry, and the third-order coefficient is zero. The fourth-order homogeneous part is exactly $q_{C_j}(z)/(2\lambda^3)$. Thus the four-jet forces $\range W\subseteq H$ by Theorem~\ref{thm:quartickernel}, which is \eqref{eq:meanonlycondition}.

Conversely, that condition gives \eqref{eq:vectorannihilation}, hence $H_zC_jz=\lambda C_jz$. Equation~\eqref{eq:meanonlyschur} is therefore $z^TC_jz/\lambda=0$ at every admissible parameter. This proves uniform screening, rather than just formal Taylor cancellation.
\end{proof}

\begin{corollary}[Exact mean-only rank with prescribed observations]\label{cor:meanrank}
Define $r_{\mathcal M}(T)$ by restricting \eqref{eq:opt} to $\row L\subseteq\mathcal M$. If $TN\ne0$, this restricted problem is infeasible. If $TN=0$, let $B_0$ have the normalized component indicators $\one_{I_a}/\sqrt{|I_a|}$, $a\in\mathcal Z$, as columns. Then
\begin{align}
 r_{\mathcal M}(T)
 &=n-\dim\bigl(H\cap\ker(TM)\bigr)\notag\\
 &=n-k_0+\rank\left(\begin{pmatrix}u^T\\TM\end{pmatrix}B_0\right).
 \label{eq:meanrank}
\end{align}
The least feasible row space is unique and is $M\bigl((H\cap\ker(TM))^\perp\bigr)$, where the orthogonal complement is taken in $\R^n$. Empty $B_0$ has rank zero. In particular,
\[
 r_{\mathcal M}(0)=
 \begin{cases}n-k_0+1,&k_0>0,\\n,&k_0=0.\end{cases}
\]
\end{corollary}
\begin{proof}
Retention requires $\row T\subseteq\mathcal M$, equivalently $TN=0$. In that case $T=(TM)M^T$ and retention is exactly $U\subseteq\ker(TM)$. Theorem~\ref{thm:meanonly} makes $H\cap\ker(TM)$ the largest permitted $U$. Rank-nullity gives the first formula and uniqueness. Expressing vectors in $H_0$ as $B_0x$ gives the second formula. When $k_0>0$, $u^TB_0$ is a nonzero row, proving the last assertion.
\end{proof}

\begin{example}[Equal response algebra, different mean-only optimum]\label{ex:aggregateblocks}
For $n=4$ compare the four-port families
\[
 (C_1,C_2,C_3,C_4)=(J_{12},-J_{12},J_{34},-J_{34})
 \quad\text{and}\quad (J_{12},0,J_{34},0).
\]
Both have the same response span, generated matrix algebra, commutant and two coordinate support components. Their $p$ and $\lambda$ also agree. The first has $K=0$, $k_0=2$, and $r_{\mathcal M}(0)=3$; the second has $K=J_{12}+J_{34}$, $k_0=0$, and $r_{\mathcal M}(0)=4$. For the first family, an optimal observation has rows
\[
 u^TM^T,\qquad (e_1-e_2)^TM^T,\qquad(e_3-e_4)^TM^T.
\]
Its one residual mean direction is $M(1,1,-1,-1)^T$. Treating each component separately would retain two mean directions per component, and would miss this shared observation. Thus the sum of component optima is not the correct joint mean-only optimum. Also, the response commutant alone cannot determine this optimum: the actual aggregate in the diagonal precision matters. These are restricted optima, not assertions that the unrestricted optima of the two families differ.
\end{example}

\subsection{Minimum rank for a reducible star family}
The preceding restriction can have a large cost. The next theorem minimizes over all linear observations, without a mean-only requirement, but for a specified response family and $T=0$.

\begin{theorem}[Unrestricted rank three for star responses]\label{thm:starrank}
Let $n\geq3$, $p=1$, and
\[
 C=\gamma(e_1w^T-we_1^T),\qquad
 \gamma\ne0,\quad w_1=0,\quad\|w\|_2=1,\quad w_i\ne0\ (i\geq2).
\]
This skew family has connected star support and is real reducible. Its exact optima are
\begin{equation}\label{eq:starrank}
 r_{\rm unif}(0)=3,\qquad r_{\mathcal M}(0)=n.
\end{equation}
An unrestricted optimum observes the three directions $b,Ne_1,Nw$. The difference between the two optima is $n-3$ and is unbounded with $n$.
\end{theorem}
\begin{proof}
The plane $S=\spanof(e_1,w)$ is invariant, its orthogonal complement is $\ker C$, and $C$ has rank two. The stated three directions are independent and contain every $E$ port $cb+NCz$, so their observation screens by Lemma~\ref{lem:schur}. This gives the upper bound three. The mean-only value is $n$ by Corollary~\ref{cor:meanrank}: the support is connected and its aggregate $C$ is nonzero.

We prove that rank at most two is impossible. Screening at zero first forces $b\in\row L$, excluding rank zero. If the rank is two, choose a unit vector $\ell\perp b$ so that $\row L=\spanof(b,\ell)$, and write $\ell=Mm+Nv$. Then
\[
 P=I-\widehat b\widehat b^T-\ell\ell^T,\qquad
 D=N^TPN=I-vv^T,\qquad \widehat b=b/\|b\|.
\]
The second-order equation is $DC=CD$, or $vv^TC=Cvv^T$. If $v\ne0$, the line spanned by $v$ is invariant under $C$. A real skew matrix is zero on an invariant real line, so $Cv=0$. The same conclusion holds for $v=0$. Thus $v\perp S$, and $PNx=Nx$ for $x\in S$. In the rank-one case $P=I-\widehat b\widehat b^T$ and this last identity also holds.

Take the fixed parameter direction $h=e_1+\gamma w$. Direct calculation gives
\[
 Ch=\gamma^2e_1-\gamma w,\qquad Ah=(I+C)h=(1+\gamma^2)e_1.
\]
Let $\Delta=\diag(NAh)$. Since $Pb=0$ and $Nh,NCh$ are fixed by $P$, the Neumann expansion of the compressed inverse shows that the coefficient of $t^4$ in $g_L(th)$ is
\[
 \frac{1}{\lambda^3}(Nh)^T\Delta P\Delta NCh.
\]
Indeed the two projected ports each contribute one factor $t$, and the second inverse coefficient is $\lambda^{-3}P\Delta P\Delta P$. Pair balance gives
\[
 \Delta Nh=\frac{1+\gamma^2}{\sqrt2}Me_1,\qquad
 \Delta NCh=\frac{\gamma^2(1+\gamma^2)}{\sqrt2}Me_1.
\]
The coefficient is consequently
\begin{equation}\label{eq:starlower}
 \frac{\gamma^2(1+\gamma^2)^2}{2\lambda^3}(Me_1)^TPMe_1.
\end{equation}
Its vanishing forces $PMe_1=0$, because $P$ is an orthogonal projector. Rank one is then impossible: $Me_1$ is not proportional to $b$. In rank two the observed space must equal $\spanof(b,Me_1)\subseteq\mathcal M$. The already-proved mean-only optimum is $n\geq3$, contradicting rank two. This proves the lower bound without assuming that screening is monotone under additional observations.
\end{proof}

The restriction $n\geq3$ is essential: for $n=2$ the response is irreducible and the unrestricted optimum is two. For $n\geq4$, this connected-support family has unrestricted optimum strictly below the mean-only value $n$.

\paragraph{Scope of the extension.}
The kernel and mean-only classification are exact, but unrestricted classification for general reducible responses and arbitrary prescribed $T$ remains open. The dimension counts use rank-nullity, and the star upper bound observes the ports directly; its lower bound uses the fourth-order obstruction.

\section{Anchored minimax bounds for screening error}\label{sec:quantitative}
Exact classification does not by itself bound the cost of using fewer observations. We now obtain such a bound for the natural zero-aggregate subfamily
\begin{equation}\label{eq:quantzeroaggregate}
 C_j^T=-C_j,\qquad \sum_j C_j=0,
 \qquad \{C_j\}_{j=1}^p\text{ real irreducible}.
\end{equation}
Oppositely paired responses satisfy the aggregate constraint; no individual response need vanish. Here $A=I$, but $Q_{BB}(z)=\lambda I+\diag(Nz)$ still varies with $z$. Require the prescribed observation $b^TB$, equivalently $Pb=0$ for the residual projector $P$. Put
\begin{equation}\label{eq:minimax}
 \varepsilon_r(\rho)=\min_{\substack{P=P^T=P^2,\ Pb=0\\\rank P=2n-r}}
 \ \max_j\sup_{\|z\|_2\leq\rho}|g_{P,j}(z)|,
\end{equation}
where $g_{P,j}$ is the Schur term in \eqref{eq:schur} for $\range Z=\range P$. This is a conditional cross-precision defect in fixed physical coordinates, not mutual information or conditional covariance. The projector may depend on $\rho$ but must be fixed across the parameter ball. Compactness ensures that the minimum is attained; compactness is not the quantitative conclusion below.

The constants use two ordinary spectral gaps. Set $s=\max_j\|C_j\|_2>0$, $a_{ij}=\max_\ell|(C_\ell)_{ij}|$, and define the weighted support Laplacian and quartic constant by
\[
 \mathcal L=\sum_{i<j}a_{ij}^2(e_i-e_j)(e_i-e_j)^T,
 \qquad \beta=\frac{\lambda_2(\mathcal L)}{8\sum_{i<j}a_{ij}}>0.
\]
Define the symmetric-commutator gap
\[
 \kappa=\min_{\substack{H=H^T,\ \tr H=0\\\|H\|_F=1}}
 \left(\sum_j\|HC_j-C_jH\|_F^2\right)^{1/2}>0.
\]
Positivity follows from Lemma~\ref{lem:irredtest}; $\kappa$ is the smallest singular value of the stacked commutator map on trace-zero symmetric matrices. This is an established construction \citep[Section 4, equations (4.3)--(4.6) of the author report]{maehara}.

\begin{theorem}[Explicit fourth-order minimax bounds]\label{thm:minimax}
Assume \eqref{eq:quantzeroaggregate}. For $1\leq r<n$, put $k=n-r$, $d_k=\min\{1,2k/n\}$, $h_k=\beta k/s$, and $\eta_k=\min\{1,(h_k/12)^2\}$. Define
\begin{align}\label{eq:radius}
 \rho_+&=\frac{c}{\sqrt2\max\{1,s\}},\\
 \rho_0&=\min\left\{\rho_+,\lambda\sqrt{\min\left\{
 1,\frac{3h_k}{17},
 \frac{\kappa\eta_k}{4\sqrt{np}\,s(1+3h_k/160)}\right\}}\right\}.
 \notag
\end{align}
For every $0<\rho\leq\rho_0$,
\begin{equation}\label{eq:minimaxbounds}
 \frac{3\beta k}{160\lambda^3}\rho^4
 \ \leq\ \varepsilon_r(\rho)
 \ \leq\ \frac{s d_k\rho^4}{2\lambda^3\left(1-d_k\rho^2/(2\lambda^2)\right)}.
\end{equation}
The lower bound permits arbitrary mixtures of means and contrasts. An explicit mean-only observation has defect at most the displayed upper bound. Thus $\varepsilon_r(\rho)=\Theta(\rho^4)$ for each fixed family and rank in this range. For $n\leq r\leq2n$, $\varepsilon_r(\rho)=0$ on every admissible ball.
\end{theorem}
The proof is in Appendix~\ref{app:quantitative}. Its additional step is an explicit coercive version of the quartic argument:
\[
 \max_j\sup_{\|v\|_2=1}|v^T\diag(v)W\diag(v)C_jv|
 \ \geq\ \beta\tr W\qquad(W\succeq0,\ Wu=0).
\]
Two-coordinate evaluations establish this bound. Second-order errors control the distance of the contrast block to $I$ via $\kappa$; finite-radius even differences then prevent second-order errors from hiding the quartic obstruction. The constants and radius are conservative, not optimal.

\begin{corollary}[Complete exchange family]\label{cor:completequant}
For the $p=n(n-1)$ responses $C_{ij,+}=J_{ij}$, $C_{ij,-}=-J_{ij}$ for every $i<j$, one has $s=1$, $\beta=1/[4(n-1)]$ and $\kappa=2\sqrt n$. For $1\leq r<n$, $k=n-r$, and $0<\rho\leq\rho_0$,
\begin{equation}\label{eq:completebounds}
 \frac{3k}{640(n-1)}\frac{\rho^4}{\lambda^3}
 \ \leq\ \varepsilon_r(\rho)
 \ \leq\ \frac{2k}{n}\frac{\rho^4}{\lambda^3}.
\end{equation}
\end{corollary}
These bounds match the $k/n$ and $\rho^4/\lambda^3$ scaling up to numerical constants on the stated $n,k$-dependent radius. They give neither an exact minimax constant nor a dimension-independent radius. The result is specific to the prescribed anchor and zero aggregate; its relation to established approximate decoupling and Gaussian compression \citep{trentelman86,chechik05} is discussed in Appendix~\ref{sec:equivalence}.

\subsection{Implications for static force transmission}\label{sec:application_summary}
Under ideal collective displacement constraints, Gaussian screening is equivalent to zero static cross susceptibility in the harmonic network of Example~\ref{ex:response}. The correspondence is standard quadratic-energy elimination \citep{dorfler}; Appendix~\ref{sec:application} derives the effective stiffness $S_L$ and susceptibility $\chi_L=S_L^{-1}$.

For $\mu I\preceq Q(z)\preceq\Lambda I$, block inversion gives
\[
 \|g_L(z)\|_2/\Lambda^2\leq\|(\chi_L)_{XE}\|_2
 \leq\|g_L(z)\|_2/\mu^2.
\]
Together with the norm conversion in Appendix~\ref{app:quantitative}, this transfers the anchored minimax bounds to worst-case static force transmission. Finite soft constraints fail at the baseline (Proposition~\ref{prop:soft}).

\section{Discussion and conclusions}
In the balanced Gaussian model, retaining prescribed boundary observables and screening internal--external dependence become one constrained compression problem. For real-irreducible skew response span, the classification determines every feasible row space and its minimum rank; all-skew responses require a sharp fourth-order certificate. Below the screening rank, the anchored zero-aggregate subfamily has optimal error of order $\rho^4$, even with observations reoptimized at each radius. This connects Green--Stokes retention with Markov-blanket screening in a specified model, without asserting universal equivalence of physical and biological boundaries.

The assumptions summarized in Section~\ref{sec:setup} are substantive: the classification uses irreducibility, while the quantitative result additionally fixes the global mean and zero aggregate response. Its constants and radius are not claimed optimal. The physical interpretation assumes ideal constraints in a static harmonic network.

Open problems include unrestricted reducible classification, arbitrary prescribed $T$ in the quantitative problem, nonzero aggregate response, and removal of the anchor. Dynamical extensions, finite-noise trade-offs and robustness under general network perturbations are outside the scope of this static analysis.

Appendix~\ref{sec:equivalence} separates the classical tools from the family-specific calculations. Its comparisons neither certify exhaustive novelty nor rule out a further reduction to Gaussian realization or coordination theory.

\paragraph{Data availability.}
This is an analytical study. All mathematical constructions, proofs, and counterexamples are given in the article. No experimental or simulation datasets were generated.

\paragraph{Author contributions and use of generative AI.}
Xuening Wu originated the research idea and wrote the first manuscript. OpenAI Codex was used during December 2026 for literature retrieval, mathematical checking, revision and preparation of Figure~\ref{fig:commonboundary}. 

\label{maintext:end}
\clearpage
\setlength{\bibsep}{0pt}

\clearpage
\appendix
\label{appendices:start}
\section{Supplementary ranks and assumption checks}\label{sec:exchange}\label{app:examples}\label{app:consequences}\label{app:checks}
\subsection{Connected exchange families and the pointwise gap}
\paragraph{Connected exchange families.}
Let $H$ be a connected simple graph on $\{1,\ldots,n\}$, $n\geq2$, and take one response $C_h=J_{ij}=e_i e_j^T-e_j e_i^T$ for each edge $h=\{i,j\}$, $i<j$. Thus $p=|E(H)|$ and any $\rho<\sqrt2c$ ensures positive weights. The Gaussian graph is $K_{p+1,2n}$; $H$ describes parameter coupling, not precision sparsity.

A symmetric matrix commuting with $J_{ij}$ has equal $i,j$ diagonal entries and zero off-diagonal entries in those rows and columns. Every vertex has a neighbour, so connectivity forces the symmetric commutant to be scalar. Lemma~\ref{lem:irredtest} verifies real irreducibility. Theorem~\ref{thm:irreducible} therefore gives the complete classification, prescribed-observation formula \eqref{eq:mainrank}, and sharp fourth-order certificate for every such $H$, including trees. In particular, the unique minimum row space for $T=0$ is $\mathcal M$, of dimension $n$. For general $T$, an optimum is $\mathcal M$ when $TN=0$, and $\mathcal F+\row T$ otherwise.

\begin{corollary}[One additional contrast can force the whole boundary]\label{cor:jump}
In the connected exchange family of Appendix~\ref{sec:exchange}, let $T_0=M^T$ and let $T_1=[M^T;RN^T]$, where $R\ne0$. Then
\[
 r_{\rm unif}(T_0)=n,\qquad r_{\rm unif}(T_1)=2n.
\]
Among representations that retain $M^TB$, the only feasible ranks are $n$ and $2n$. In particular, a single prescribed nonzero contrast of rank one forces $n$ additional boundary dimensions, of which $n-1$ go beyond the newly prescribed observation.
\end{corollary}
\begin{proof}
If a row space contains $\mathcal M$, the first alternative of Theorem~\ref{thm:irreducible} is exactly $\mathcal M$. Under the second alternative it also contains $\mathcal N$, and is therefore all of $\R^{2n}$. A nonzero contrast excludes the first alternative.
\end{proof}

The obstruction concerns every intermediate refinement retaining the pair means, not just one instance of conditioning-induced dependence.

\begin{proposition}[Classical fixed-law optimum with prescribed observations]\label{prop:pointwise}
Fix one centered jointly Gaussian law of $(X,E,B)$ with $\Cov(B)\succ0$ and $X\indep E\mid B$. For any $T$, minimize $\rank L$ subject to $\row T\subseteq\row L$ and $X\indep E\mid LB$. Then
\begin{equation}\label{eq:classicalT}
 r_{\rm point}(T)=\rank T+\rank\Cov(X,E\mid TB).
\end{equation}
This is a specialization of the classical Gaussian realization result \citep[Propositions 3.4--3.5]{vp81}, not a new rank theorem. In particular, scalar $X$ gives $r_{\rm point}(T)\leq\rank T+1$.
\end{proposition}
\begin{proof}
Remove redundant rows of $T$, without changing its row space, and put $F=TB$, $Y_1=(X,F)$, $Y_2=(E,F)$. These last two vectors share coordinates and may be jointly degenerate. The proof therefore uses their Gaussian linear spans, rather than assuming an invertible joint covariance.

For any feasible $L$, $Y_1\indep Y_2\mid LB$, so
\[
 \Cov(Y_1,Y_2)
 =\Cov\bigl(\mathbb E[Y_1\mid LB],\mathbb E[Y_2\mid LB]\bigr).
\]
The conditional means are linear in $LB$, giving the lower bound $\rank L\geq\rank\Cov(Y_1,Y_2)$.

For attainment define $U=\mathbb E[Y_1\mid B]$ and $V=\mathbb E[Y_2\mid U]$. The residual $\epsilon=Y_1-U$ is independent of $(B,Y_2)$: its covariance with $B$ is zero by projection, and its covariance with $Y_2$ is zero by $Y_1\indep Y_2\mid B$. Hence it is independent of $(U,Y_2)$. Likewise $\eta=Y_2-V$ is independent of $U$ by Gaussian projection and independent of $\epsilon$; thus it is independent of $(U,Y_1)$. Since $V$ is a function of $U$, it follows that $Y_1\indep Y_2\mid V$. Both conditional expectations retain the shared component $F$, so $F$ is recovered from $V$.

To count dimensions, choose independent coordinates on the support of $U$. Gaussian regression there gives
\[
 \rank\Cov(V)=\rank\Cov(Y_2,U)
 =\rank\Cov(Y_2,Y_1),
\]
where the last equality uses the independence of $\epsilon$ and $Y_2$. The vector $V$ is linear in $B$, and $\Cov(B)\succ0$ identifies its covariance rank with the row rank of that map. Selecting independent rows therefore attains the lower bound while retaining $F$.

Finally $\Cov(F)\succ0$. Eliminating this block from the cross-covariance matrix by invertible row and column operations gives
\[
 \rank\Cov(Y_1,Y_2)=\rank T+\rank\Cov(X,E\mid F).
\]
For $T=0$ the empty $F$ block is simply omitted. This proves \eqref{eq:classicalT}.
\end{proof}

\begin{corollary}[An unbounded uniform versus pointwise gap]\label{cor:gap}
In the connected exchange family of Appendix~\ref{sec:exchange}, for $T_1=[M^T;e_i^TN^T]$, let $r_z(T_1)$ allow $L$ to depend on $z$. Then
\[
 \max_z r_z(T_1)=n+2,\qquad
 r_{\rm unif}(T_1)-\max_z r_z(T_1)=n-2.
\]
Thus the gap is unbounded as $n\to\infty$.
\end{corollary}
\begin{proof}
By Proposition~\ref{prop:pointwise}, the fixed-law optimum is at most $\rank T_1+1=n+2$. Equivalently, appending $a(z)^TB$ to $T_1B$ kills the residual $X$ port and has rank at most $n+2$. Conversely, $i$ has a neighbour $j$ in $H$. Given $T_1B$, the contrast residual projector is $P_i=I-e_i e_i^T$, and its precision is $\lambda I$. The cross term with port $\{i,j\}$ is $z^TP_iJ_{ij}z/\lambda=\pm z_i z_j/\lambda$. Choose a parameter in the ball with $z_i z_j\ne0$. Screening fails at rank $n+1$; any rank-$n+1$ observation retaining $T_1$ has exactly its row space. Hence its pointwise optimum is $n+2$. The uniform value follows from Corollary~\ref{cor:jump}. The pointwise optimum is a classical specialization; the additional conclusion is the simultaneous optimum and its gap from the pointwise value.
\end{proof}

\subsection{Response families and essential assumptions}
\begin{example}[Full rotation-algebra generation is unnecessary]\label{ex:quaternion}
On $\R^4$, put $C_1=J_{12}+J_{34}$ and $C_2=J_{13}-J_{24}$. Direct multiplication gives
\[
 C_1^2=C_2^2=-I,\qquad C_1C_2=-C_2C_1.
\]
For any nonzero $v$, the four vectors $v,C_1v,C_2v,C_1C_2v$ are orthogonal and have the same norm. This follows because $C_1,C_2,C_1C_2$ are skew-symmetric orthogonal matrices and their pairwise products are, up to sign, the third. Any nonzero common invariant subspace therefore contains a basis of $\R^4$. The family is real irreducible. Its response span contains no elementary exchange at all; its generated Lie algebra is the three-dimensional span of $C_1,C_2,C_1C_2$, not the six-dimensional $\mathfrak{so}(4)$. Nevertheless the full dichotomy and sharp four-jet hold. These familiar quaternionic matrices are an illustration of the theorem, not a new representation-theoretic construction.
\end{example}

\begin{example}[The mixed-family hypothesis is not necessary]\label{ex:mixednecessity}
For $n\geq2$ take one response $C_1=I$. Then $\mathcal S=\{0\}$ is reducible. Nevertheless the second-order equation is $2D=0$, so the only feasible spaces are superspaces of $\mathcal F$, with exact optimum $\dim(\mathcal F+\row T)$ and a sharp second-order certificate. Thus the necessity assertion in Theorem~\ref{thm:irreducible} cannot be transferred from all-skew families to arbitrary mixed responses.
\end{example}

\begin{example}[A lower-dimensional parameter set changes the answer]
Take $n=2$ and the single rotation of Appendix~\ref{sec:exchange}, but restrict $z$ to $(t,0)$ in a small interval. Observing the pair means and the second contrast leaves the residual projector $P=\diag(1,0)$ in contrast coordinates. Then $z^TPJz=0$ for every allowed parameter. This rank-three representation is feasible on the line but infeasible on an open two-dimensional ball. The full-dimensional parameter domain is essential for coefficient comparison.
\end{example}

\begin{example}[Balance matters even though every weight stays positive]
In the four-boundary example, increase both $X$-edge weights in the first pair by $\delta>0$. The contrast port vector is unchanged, but the residual precision given pair means becomes $\diag(\lambda+\delta,\lambda)$. Its cross term is
\[
 z_1z_2\left(\frac1{\lambda+\delta}-\frac1\lambda\right),
\]
which is nonzero for $z_1z_2\ne0$. The pair means no longer screen. This is a positive-weight perturbation on the same graph, not a change to signed weights or to an improper law. The exact rank results should not be interpreted as quantitative robustness results.
\end{example}

\begin{remark}[Screening is weaker than full conditional sufficiency]
For nonzero $z$ in the pure exchange family, observing $M^TB$ does not recover the contrast $z^TN^TB$ entering the conditional mean of $X$ given $B$: indeed $Q_{XX}=\mu+2nc$ and $\mathbb E[X\mid B]=a(z)^TB/Q_{XX}$. The conditional law of $X$ given the full boundary is therefore not retained. Nevertheless the two sides are screened by the pair means. Under the second branch of Theorem~\ref{thm:irreducible}, all port forms are observed, so the full side conditional laws given $B$ are retained. These are distinct mechanisms.
\end{remark}

\section{Proofs of the quantitative bounds}\label{app:quantitative}
All norms without a subscript in this appendix are Euclidean operator norms. The response family is fixed. We prove inequalities uniformly over the entire projector class in \eqref{eq:minimax}; no optimizer is assumed independent of the radius.

\begin{lemma}[Explicit quartic coercivity for zero aggregate]\label{lem:quantcoercivity}
Let $C_j$ be skew-symmetric with connected union support, and let $\beta$ be as in Section~\ref{sec:quantitative}. If $W=W^T\succeq0$ and $Wu=0$, then
\[
 \delta(W):=\max_j\sup_{\|v\|=1}|q_{C_j}(v)|\geq\beta\tr W,
 \qquad q_C(v)=v^T\diag(v)W\diag(v)Cv.
\]
No idempotence or irreducibility is required in this lemma. These are the model's quartics when the aggregate response is zero.
\end{lemma}
\begin{proof}
For an edge $\{i,j\}$ choose an actual response $C$ with $|C_{ij}|=a_{ij}$. At $v=xe_i+ye_j$, $x^2+y^2=1$,
\[
 q_C(v)=C_{ij}xy\{(W_{ii}-W_{ij})x^2+(W_{ij}-W_{jj})y^2\}.
\]
Subtract its value at $ye_i+xe_j$. For $x=\cos(\pi/8)$, $y=\sin(\pi/8)$, one has $xy(x^2-y^2)=1/4$, giving
\[
 a_{ij}(e_i-e_j)^TW(e_i-e_j)\leq8\delta(W).
\]
Positivity supplies the sign of the quadratic form. Multiply by $a_{ij}$ and sum over edges. Since $W$ is supported in $u^\perp$,
\[
 \lambda_2(\mathcal L)\tr W\leq\tr(W\mathcal L)
 \leq8\delta(W)\sum_{i<j}a_{ij}.
\]
This is the claimed bound. The last spectral-gap inequality is the classical graph Poincare inequality; the two-coordinate identity connects it to these quartics.
\end{proof}

\begin{proof}[Proof of Theorem~\ref{thm:minimax}: the lower bound]
Fix any feasible $P$ of observation rank $r<n$ and write, in mean/contrast coordinates,
\[
 P=\begin{pmatrix}W&V\\V^T&D\end{pmatrix},\quad
 Wu=0,\quad 0\preceq W,D\preceq I,\quad V^TV=D-D^2.
\]
Moreover $\rank(I-D)\leq r<n$, so $D$ has eigenvalue $1$, and
\begin{equation}\label{eq:traceWquant}
 \tr W=2n-r-\tr D\geq n-r=k.
\end{equation}
For a unit vector $v$, let $\Delta_v=\diag(Nv)$, so $\|\Delta_v\|\leq1/\sqrt2$. The anchor $Pb=0$ removes the constant port terms. A Neumann expansion on $\range P$ gives
\[
 g_{P,j}(tv)=\sum_{\ell=0}^{\infty}
 \frac{(-1)^\ell t^{\ell+2}}{\lambda^{\ell+1}}
 (Nv)^TP(\Delta_vP)^\ell NC_jv,
 \qquad |t|<\sqrt2\lambda.
\]
For its even part $F_{v,j}(t)=[g_{P,j}(tv)+g_{P,j}(-tv)]/2$ write
\begin{align*}
 F_{v,j}(t)&=a_2(v,j)t^2+a_4(v,j)t^4+R_{v,j}(t),\\
 a_2(v,j)&=v^TDC_jv/\lambda,\\
 a_4(v,j)&=(Nv)^TP\Delta_vP\Delta_vPNC_jv/\lambda^3.
\end{align*}
With $s=\max_j\|C_j\|$, the uniform remainder estimates are
\begin{align}\label{eq:evenremainders}
 |F(t)-a_2t^2|&\leq\frac{s t^4}{2\lambda^3(1-t^2/(2\lambda^2))},\\
 |R(t)|&\leq\frac{s t^6}{4\lambda^5(1-t^2/(2\lambda^2))}.\notag
\end{align}
Set $\varepsilon=\max_j\sup_{\|z\|\leq\rho}|g_{P,j}(z)|$ and $\delta_2=\max_{v,j}|a_2(v,j)|$, with $\|v\|=1$. Since $\rho\leq\lambda$,
\begin{equation}\label{eq:delta2bound}
 \delta_2\leq\varepsilon/\rho^2+s\rho^2/\lambda^3.
\end{equation}
For $\alpha=\tr D/n$, skew-symmetry gives
\[
 \|[D,C_j]\|\leq2\lambda\delta_2,\qquad
 \|D-\alpha I\|_F\leq2\lambda\sqrt{np}\,\delta_2/\kappa.
\]
Because $D$ has eigenvalue $1$, it follows that
\begin{equation}\label{eq:DnearI}
 \eta:=\|I-D\|\leq4\lambda\sqrt{np}\,\delta_2/\kappa.
\end{equation}
The matrix $P_0=\diag(W,I)$ is a contraction, although it need not be a projector. The projector identity gives $\|V\|\leq\sqrt\eta$, and hence
\[
 \|P-P_0\|\leq\sqrt\eta+\eta.
\]
Replacing the three occurrences of $P$ in $a_4$ by $P_0$, one at a time, and using the pair-balance identity yields
\begin{equation}\label{eq:quarticperturb}
 \left|a_4(v,j)-\frac{q_{C_j}(v;W)}{2\lambda^3}\right|
 \leq\frac{3s}{2\lambda^3}(\sqrt\eta+\eta)
 \leq\frac{3s\sqrt\eta}{\lambda^3}\quad(\eta\leq1).
\end{equation}

Suppose, towards a contradiction, that
$\varepsilon<3\beta k\rho^4/(160\lambda^3)$.
Equations~\eqref{eq:delta2bound}--\eqref{eq:DnearI} and the third radius restriction in \eqref{eq:radius} imply $\eta\leq\eta_k$. The coercivity lemma, \eqref{eq:traceWquant} and \eqref{eq:quarticperturb} consequently imply
\begin{equation}\label{eq:a4lower}
 \max_{v,j}|a_4(v,j)|\geq\frac{\beta k}{2\lambda^3}
 -\frac{3s\sqrt{\eta_k}}{\lambda^3}
 \geq\frac{\beta k}{4\lambda^3}.
\end{equation}
On the other hand, subtracting $4F(\rho/2)$ from $F(\rho)$ cancels the quadratic term. By \eqref{eq:evenremainders},
\begin{align}\label{eq:a4upper}
 |a_4(v,j)|
 &\leq\frac{20\varepsilon}{3\rho^4}
 +\frac{17s\rho^2}{48\lambda^5(1-\rho^2/(2\lambda^2))}\\
 &\leq\frac{20\varepsilon}{3\rho^4}
 +\frac{17s\rho^2}{24\lambda^5}
 \leq\frac{20\varepsilon}{3\rho^4}+\frac{\beta k}{8\lambda^3}.\notag
\end{align}
The last step uses the second radius restriction. Our strict assumption on $\varepsilon$ makes this less than $\beta k/(4\lambda^3)$, contradicting \eqref{eq:a4lower}. The argument is uniform in $P$, so taking the minimum proves the lower bound, including when the optimizing projector changes with $\rho$.
\end{proof}

\begin{proof}[Proof of Theorem~\ref{thm:minimax}: construction for the upper bound]
Take any $k$ columns from a real orthonormal Fourier basis of $u^\perp$, and let $W$ be the projector onto their span. The sine/cosine entries have modulus at most $\sqrt{2/n}$; for even $n$, the alternating column has modulus $1/\sqrt n$. Such a basis exists for every $n\geq2$. Thus $W$ has rank $k$, $Wu=0$, and $\max_i W_{ii}\leq d_k$. Observe the $r=n-k$ mean directions in $(\range W)^\perp$. This has residual projector $\diag(W,I)$ and retains $b^TB$.

Put $B_z=\diag(z)W\diag(z)\succeq0$. Eliminating the residual means gives
\[
 H_z=\lambda I-B_z/(2\lambda),\qquad
 g_{P,j}(z)=z^TH_z^{-1}C_jz.
\]
Here $\|B_z\|\leq\tr B_z\leq d_k\|z\|^2$. Since $z^TC_jz=0$, subtracting the zeroth term of the inverse series gives
\[
 |g_{P,j}(z)|\leq
 \frac{s d_k\|z\|^4}{2\lambda^3(1-d_k\|z\|^2/(2\lambda^2))}.
\]
The denominator is positive on the stated radius. The bound $\rho\leq\rho_+$ ensures that every side--boundary edge weight is at least $c/2$ (optional fixed $E$-side edges remain positive); thus the construction lies in the original positive-weight model. Finally, for rank $n$ observe $\mathcal M$, and for each rank from $n+1$ to $2n$ choose a superspace of $\mathcal F$ of that dimension. These spaces screen exactly by Theorem~\ref{thm:irreducible}. This argument does not assume screening is monotone under arbitrary additional observations.
\end{proof}

\begin{proof}[Proof of Corollary~\ref{cor:completequant}]
The complete support graph has $a_{ij}=1$, $\lambda_2(\mathcal L)=n$ and $\sum_{i<j}a_{ij}=n(n-1)/2$, giving the stated $\beta$. For every symmetric $H$, direct expansion over the skew matrix basis gives
\[
 \sum_{i<j}\|[H,J_{ij}]\|_F^2
 =2n\|H-(\tr H/n)I\|_F^2.
\]
For completeness, this identity can be checked after orthogonally diagonalizing $H$: the sum is unchanged by orthogonal conjugation because the $J_{ij}/\sqrt2$ form an orthonormal basis of skew matrices. For diagonal $H$ it equals $2\sum_{i<j}(H_{ii}-H_{jj})^2$. Including both response signs doubles the sum, so $\kappa=2\sqrt n$. Irreducibility follows from this positive commutator gap. Substitution in Theorem~\ref{thm:minimax}, using $d_k\leq2k/n$ and $\rho\leq\lambda$, proves the bounds.
\end{proof}

\begin{example}[Why a family-independent positive constant fails]\label{ex:quantdegeneration}
Take $n=4$, retain all six ports, and let the responses be
\[
 J_{12},-J_{12},\quad tJ_{23},-tJ_{23},\quad J_{34},-J_{34},
 \qquad 0\leq t\leq1.
\]
The aggregate is zero, $s=1$, and $\lambda=\mu+7c$ is fixed. For $t>0$ the edge generators of the connected path have scalar symmetric commutant: commuting with $J_{ij}$ makes the two diagonal entries equal and all off-diagonal entries in the two corresponding rows vanish; propagation along the path gives a scalar matrix. Thus the family is irreducible. At $t=0$ it is reducible.

Let $w=(1,1,-1,-1)^T/2$, $W=ww^T$, and observe the three mean directions orthogonal to $w$. This retains the anchor. For the $12$ and $34$ responses, $W\diag(z)C_jz=0$ because $w$ is constant on each of those pairs. Their defects vanish identically. The only remaining responses have norm $t$, so, for $0<\rho\leq\rho_+$, the upper-bound proof with $\max_i W_{ii}=1/4$ gives
\[
 \varepsilon_3(\rho)\leq
 \frac{t\rho^4}{8\lambda^3(1-\rho^2/(8\lambda^2))}.
\]
At $t=0$ this rank-three observation screens exactly although $3<n$. Thus the irreducibility assumption cannot be dropped, and no positive lower constant uniform over these normalized families is possible. For $t>0$ the observation has nonzero defect: the two-coordinate identity on edge $23$ has $(e_2-e_3)^TW(e_2-e_3)=1$. This is an analytic degeneration, not a numerical scan. It does not show that our particular spectral constants or radius are optimal.
\end{example}

\subsection{Static force-transfer bounds}
Here we translate the Schur defect into a standard response quantity using classical block-inverse identities. Let $\Lambda$ be any uniform bound for $\|Q(z)\|$ on the ball. For the graph with no extra side edges one may take
\[
 \Lambda=\mu+2\max\{2n,p+1\}
 \left(c+\rho\max\{1,s\}/\sqrt2\right).
\]
Indeed the graph's maximum weighted degree is at most $\max\{2n,p+1\}$ times the largest edge weight, and a weighted Laplacian has norm at most twice its maximum weighted degree, by its quadratic form. Fixed extra $E$-side edges can instead be included in the degree bound.

Restriction to the constrained coordinates and elimination of the residual boundary give $\mu I\preceq S_L\preceq\Lambda I$: its quadratic form is the minimum over residual boundary displacements, bounded below using $Q\succeq\mu I$ and above by setting those residual displacements to zero. Write
\[
 S_L=\begin{pmatrix}a_L&-g_L\\-g_L^T&B_L\end{pmatrix},\qquad
 h_L=a_L-g_LB_L^{-1}g_L^T.
\]
Both $B_L$ and $h_L$ have spectral bounds $\mu,\Lambda$. The force-to-displacement cross response satisfies
\begin{equation}\label{eq:forcebounds}
 (S_L^{-1})_{XE}=h_L^{-1}g_LB_L^{-1},\qquad
 \frac{\|g_L\|_2}{\Lambda^2}
 \leq\|(S_L^{-1})_{XE}\|_2
 \leq\frac{\|g_L\|_2}{\mu^2}.
\end{equation}
The row norm is the largest displacement at $X$ caused by a unit Euclidean force on the $E$ side, with the collective boundary coordinates fixed. If $\mathcal A_r(\rho)$ is its best worst-case value over the same rank-$r$ anchored observations, then
\begin{equation}\label{eq:forcerankbounds}
 \frac{\varepsilon_r(\rho)}{\Lambda^2}
 \leq\mathcal A_r(\rho)
 \leq\frac{\sqrt p\,\varepsilon_r(\rho)}{\mu^2}.
\end{equation}
For the upper bound use a minimizer of the Schur defect; the minimizers of the two objectives need not coincide. Theorem~\ref{thm:minimax} therefore gives a fourth-order optimal force-transfer law for each fixed network family. These inequalities do not give matching dimension factors for the force norm when $p$ grows.

\section{Comparison with related theory}\label{sec:equivalence}
The comparisons below distinguish classical reductions from the family-specific calculations. They are bounded by the sources inspected: differences between stated problems do not prove mathematical inequivalence, and exhaustive novelty is not certified.

\subsection{Gaussian realization and coordination}
Fixed-law Gaussian realization, including prescribed observations, is classical \citep[Propositions 3.4--3.5]{vp81}\citep{vp83}. Proposition~\ref{prop:pointwise} gives its specialization to observations of the supplied boundary. ``Strong'' realization does not mean a common observation across a parameter family; a later weak-realization application restates the classical parametrization \citep[Theorem III.1]{cv20}. Van Putten and van Schuppen's change-of-measure theorem \citep[Theorem 3.6]{vp85} also covers the pointwise criterion: the Gaussian density ratio factors into $(X,LB)$ and $(E,LB)$ terms precisely when its logarithm has no $X$--$E$ quadratic term.

With $\Sigma(z)=Q(z)^{-1}$ and independent rows of $L$, the common-map constraint is exactly
\[
 \Sigma_{XE}(z)=\Sigma_{XB}(z)L^T
 [L\Sigma_{BB}(z)L^T]^{-1}L\Sigma_{BE}(z)
 \quad\text{for every }z,
\]
together with $\row T\subseteq\row L$. These classical covariance equations retain the objective and constraints but do not evaluate their common solution set. Corollary~\ref{cor:gap} shows why the worst pointwise optimum cannot replace the uniform optimum. Stacking finitely many independent laws remains Gaussian but requires an additional shared-map constraint $I_k\otimes L$; unrestricted realizations may mix copies or use different maps.

Gaussian coordination and conditional orthogonality already occur in van Schuppen \citep[Definition 7.2]{vs11}, Caines, Deardon and Wynn \citep[Theorem 6.1, pp.~72--75]{caines03}, and Caines and Wynn \citep[Definition 2.2 and Theorem 2.2]{caines07}; see also \citep[Theorems 2--4]{caines09}. Ordinary feedback freeness allows contemporaneous common inputs, whereas strong feedback freeness imposes additional restrictions. For fixed $z,L$, regression on $Y=LB$ gives $X=H_X(z)Y+\epsilon_X$ and $E=H_E(z)Y+\epsilon_E$, with mutually independent residuals exactly when $g_L(z)=0$. Thus Gaussian coordination can represent this problem. The common coefficient map on the original boundary, its retention constraint and its minimum rank still have to be determined.

The equivalent commuting-projection condition is likewise established \citep[Section 1.2, equation (1.5)]{hibi22}. Its covariance inner product generally varies with $z$, so separate diagonalization does not determine a fixed $L$. Geometric subspace conditions \citep[Definition 3.1]{ran} require covariance or noise conditions to imply probabilistic independence. Coordinator projector equations and rank optimization are also established \citep[Proposition III.2]{kempker09}\citep[Section 4.3, equation (50)]{kempker}; they should not be identified with our observation-rank objective without an explicit reduction. The dynamic-state dimension in coordinated Kalman realization \citep[Theorem 2]{jozsa} is a different stated objective.

\subsection{Common feedback and finite certificates}
Conte and Perdon \citep[Propositions 2.3, 3.1 and 3.5; Procedure 3.2]{conte} give constructive simultaneous disturbance decoupling under left-invertibility assumptions. Their invariant spaces may vary with the parameter; the feedback is common. For polynomial families, degree bounds and interpolation reduce the common-feedback conditions to a finite Cartesian parameter grid. Thus common design and finite algebraic tests are established ideas. Otsuka \citep[Definition 2.1, Lemmas 2.3--2.4 and Problem 3.1]{otsuka97} also treats common feedback over affine families; its incomplete-state-feedback solvability condition is sufficient, not a general necessary-and-sufficient boundary-rank theorem.

A reduction of our problem must preserve $P=P^T=P^2$, $TP=0$, the projected ports, and objective $2n-\tr P$, where $P$ projects onto $\ker L$. In particular a finite feedback penalty cannot simply replace a hard constraint (Proposition~\ref{prop:soft}). We have not established a reduction deriving the explicit classification or minimax law from these feedback results. Even without that reduction, finite jet sufficiency follows from elementary algebra:

\begin{proposition}[Elementary adjugate bound]\label{prop:adjugate}
Suppose the port vectors and boundary precision are affine in the parameters on a domain containing an open neighbourhood of zero, and the residual precision is positive definite there. For a fixed $L$ with $m=\dim\ker L\geq1$, vanishing of all derivatives of $g_L$ at zero of total order at most $m+1$ forces $g_L$ to vanish wherever the residual precision is invertible in that domain.
\end{proposition}
\begin{proof}
Put $R(z)=Z^TQ_{BB}(z)Z$ and $d(z)=\det R(z)$, with $d(0)>0$. Each scalar numerator
\[
 p_j(z)=a(z)^TZ\operatorname{adj}(R(z))Z^Td_j(z)
\]
is a polynomial of degree at most $1+(m-1)+1=m+1$, and $p_j=d\,g_{L,j}$. The product rule shows that a zero $(m+1)$-jet of $g_{L,j}$ gives a zero $(m+1)$-jet of $p_j$. All coefficients of that polynomial therefore vanish. Dividing by $d$ wherever it is nonzero proves the assertion. For $m=0$ the condition is vacuous.
\end{proof}

The family-specific assertion is a dimension-independent order-four certificate that is sufficient for all observations and sharp over the observation class for each irreducible all-skew family; finite verifiability itself is classical. The commutant test supplies the second-order reduction, but $L=b^T$ passes that test and fails at fourth order; Lemma~\ref{lem:quarticrigidity} supplies the remaining argument. The number of derivatives may grow with dimension. Parameter-varying realization tests \citep[Theorems 4 and 8]{lpv} involve scheduling sequences or ordered products, while the same parameter is used throughout each law here: $z^TJ_hz=0$ does not imply $v^TJ_hw=0$ for independently chosen $v,w$. These distinctions limit direct substitutions, not more elaborate possible reductions.

\subsection{Approximation and algebraic conditional independence}\label{sec:algebraicci}
Approximate decoupling predates this work. Trentelman \citep[Theorems 5.2 and 7.1]{trentelman86} gives necessary and, under an additional hypothesis, sufficient geometric conditions for small disturbance response with a peaking constraint. Chechik et al.\ \citep[Theorem 3.1]{chechik05} give spectral compression trade-offs for noisy linear representations of a fixed Gaussian law. Our objective instead uses a deterministic, anchored, rank-constrained observation shared across a parameter ball. For nonconstant deterministic $LB$ and nondegenerate Gaussian $B$, $I(B;LB)=\infty$, so direct substitution into the information-bottleneck penalty is not a finite-objective comparison. A derivation of Theorem~\ref{thm:minimax} must preserve the radius-dependent optimization and its two-sided fourth-order scaling.

Kahle, Rauh and Sullivant \citep[Proposition 3.10, Remark 3.12 and Theorem 5.6]{krs17} describe Gaussian conditional independence by covariance minors and graph constraints by trek separation. Polynomial encoding after clearing nonzero denominators is therefore classical. The present quartic certificate concerns parameter jets after imposing the balanced relations, not the appearance of degree-four polynomials in a conditional-independence ideal. Drton et al.\ \citep[Theorem 3.4 and Corollary 3.6]{dhhm24} study factorization and saturation with an additional Gaussian conditional independence; their Theorem 6.1 compares bounds on partial correlations with the same conditioning set. Its displayed conclusion does not give the anchored rank-constrained minimax law here.

The graph gap, commutator gap, inverse-series estimates and Fourier construction in Appendix~\ref{app:quantitative} are established tools. Here these tools yield two-sided bounds, with the lower-bound argument uniform over radius-dependent observations. The inspected results have not supplied a direct derivation of that bound or the complete common-map classification; this is a search-bounded comparison, not an originality certification.

\section{Static response and ideal constraints}\label{sec:application}
\subsection{Standard static-response correspondence}
Interpret graph weights as spring stiffnesses, with scalar displacements $q=(x,b_B,e)$ and grounding stiffness $\mu$. The energy is
\begin{equation}\label{eq:energy}
 U_z(q)=\frac{\mu}{2}\sum_v q_v^2+
 \frac12\sum_{\{v,w\}}w_{vw}(z)(q_v-q_w)^2
 =\frac12q^TQ(z)q.
\end{equation}
For a consistent ideal constraint $Lb_B=\ell$, write $b_B=b_0(\ell)+Z\eta$, where the columns of $Z$ form an orthonormal basis of $\ker L$, and put $s=(x,e)$. Minimizing $U_z-f^Ts$ over $\eta$, or integrating it in the Gibbs law at inverse temperature $\beta>0$, gives
\begin{equation}\label{eq:effS}
 S_L=Q_{ss}-Q_{sB}Z(Z^TQ_{BB}Z)^{-1}Z^TQ_{Bs}\succ0,
\end{equation}
with the second term omitted for $\ker L=0$. The offset changes only linear terms; the Gaussian determinant term is independent of $s$. Consequently
\[
 \bar s=S_L^{-1}(f+f_L^{\rm con}),\qquad
 \chi_L=\frac{\partial\bar s}{\partial f}=S_L^{-1},\qquad
 \Cov(s\mid LB=\ell)=\beta^{-1}\chi_L.
\]
Here $f_L^{\rm con}$ is the constraint-induced force. These are standard quadratic-energy identities \citep{dorfler}.

\begin{corollary}[Static response interpretation]\label{cor:response}
In the connected exchange family, a fixed collective hard constraint gives zero static cross susceptibility from every $E$ force to $X$, for every parameter, if and only if its row space is $\mathcal M$ or contains $\mathcal F$. More generally, for any fixed $L$ and any nonnegative integer $k$, the $k$-jet at zero of the vector $(\chi_L)_{XE}$ vanishes if and only if the $k$-jet of $g_L$ vanishes. Hence zero derivatives through total order four of this cross response certify exact isolation throughout the family; order three is insufficient.
\end{corollary}
\begin{proof}
Write $S_L=\left(\begin{smallmatrix}a_L&-g_L\\-g_L^T&D_L\end{smallmatrix}\right)$ and $H_L=D_L-a_L^{-1}g_L^Tg_L\succ0$, where $a_L>0$. Block inversion gives
\begin{equation}\label{eq:response}
 (\chi_L)_{XE}=a_L^{-1}g_LH_L^{-1},\qquad
 g_L=a_L(\chi_L)_{XE}H_L.
\end{equation}
The flanking factors are analytic and invertible near zero, so both identities preserve vanishing through any specified total degree. The classification and sharp order follow from Theorem~\ref{thm:irreducible}, with its exchange-family hypothesis verified in Appendix~\ref{sec:exchange}.
\end{proof}

\subsection{Finite soft constraints and observation noise}
\begin{proposition}[Finite soft constraints cannot screen the baseline]\label{prop:soft}
Replace the hard constraint by the finite penalty
\[
 \tfrac12(Lb_B-\ell)^T\Gamma(Lb_B-\ell),\qquad 0\preceq\Gamma<\infty.
\]
For every $L$, the baseline network $z=0$ has nonzero cross susceptibility. Consequently no such finite penalty gives exact isolation uniformly over the family. Likewise, in the unit-temperature Gaussian model, observations $Y=LB+\xi$ with independent $\xi\sim\mathcal N(0,R_\xi)$ and $R_\xi\succ0$ cannot give exact screening at the baseline.
\end{proposition}
\begin{proof}
The residual boundary stiffness at zero is
\[
 R_0=\lambda I+L^T\Gamma L\succ0.
\]
Every port still equals $cb$, so eliminating the boundary produces, for each $E$ port, the strictly positive Schur scalar
\[
 g_{0,h}=c^2 b^TR_0^{-1}b>0.
\]
The effective cross stiffness is therefore nonzero, and invertibility in \eqref{eq:response} rules out zero cross susceptibility. For a noisy observation at unit temperature, the likelihood adds $L^TR_\xi^{-1}L$ to the boundary precision; the same argument applies with $\Gamma=R_\xi^{-1}$. Observation values change only linear terms. For the soft mean constraint $L=M^T$, $\Gamma=\gamma I$,
\[
 g_{0,h}=\frac{2nc^2}{\lambda+\gamma}>0
\]
at every finite $\gamma$, tending to zero only as $\gamma\to\infty$.
\end{proof}


\begingroup\small
\begin{thebibliography}{99}
\bibitem{hojsgaard}
S.~H\o jsgaard and S.~L. Lauritzen.
\newblock Graphical Gaussian models with edge and vertex symmetries.
\newblock \emph{Journal of the Royal Statistical Society: Series B}, 70(5):1005--1027, 2008.
\newblock \url{https://doi.org/10.1111/j.1467-9868.2008.00666.x}.
\bibitem{gehrmann}
H.~Gehrmann and S.~L. Lauritzen.
\newblock Estimation of means in graphical Gaussian models with symmetries.
\newblock \emph{Annals of Statistics}, 40(2):1061--1073, 2012.
\newblock \url{https://doi.org/10.1214/12-AOS991}.
\bibitem{vp81}
C.~van Putten and J.~H. van Schuppen.
\newblock The weak and strong Gaussian probabilistic realization problem.
\newblock CWI report BW 149/81, 1981.
\newblock \url{https://ir.cwi.nl/pub/9620/9620D.pdf}.
\bibitem{vp83}
C.~van Putten and J.~H. van Schuppen.
\newblock The weak and strong Gaussian probabilistic realization problem.
\newblock \emph{Journal of Multivariate Analysis}, 13(1):118--137, 1983.
\newblock \url{https://doi.org/10.1016/0047-259X(83)90008-8}.
\bibitem{vp85}
C.~van Putten and J.~H. van Schuppen.
\newblock Invariance properties of the conditional independence relation.
\newblock \emph{Annals of Probability}, 13(3):934--945, 1985.
\newblock \url{https://ir.cwi.nl/pub/1787/1787D.pdf}.
\bibitem{maehara}
T.~Maehara and K.~Murota.
\newblock Algorithm for error-controlled simultaneous block-diagonalization of matrices.
\newblock \emph{SIAM Journal on Matrix Analysis and Applications}, 32(2):605--620, 2011.
\newblock \url{https://doi.org/10.1137/090779966}.
\newblock Inspected author report: \url{https://www-new.keisu.t.u-tokyo.ac.jp/data/2009/METR09-53.pdf}.
\bibitem{aam}
F.~Achleitner, A.~Arnold, and V.~Mehrmann.
\newblock Hypocoercivity and controllability in linear semi-dissipative Hamiltonian ordinary differential equations and differential-algebraic equations.
\newblock \emph{ZAMM}, article e202100171, published online 2021.
\newblock \url{https://doi.org/10.1002/zamm.202100171}.
\bibitem{ran}
A.~C.~M. Ran and J.~H. van Schuppen.
\newblock Control for coordination of linear systems.
\newblock \emph{Proceedings of MTNS 2008}, 2008.
\newblock \url{https://ir.cwi.nl/pub/13362/13362D.pdf}.
\bibitem{kempker}
P.~L. Kempker, A.~C.~M. Ran, and J.~H. van Schuppen.
\newblock Construction and minimality of coordinated linear systems.
\newblock \emph{Linear Algebra and its Applications}, 452:202--236, 2014.
\newblock \url{https://doi.org/10.1016/j.laa.2014.03.040}.

\bibitem{vs11}
J.~H. van Schuppen.
\newblock Control of distributed stochastic systems: Introduction, problems, and approaches.
\newblock Preprints of the 18th IFAC World Congress, 2011.
\newblock \url{https://skoge.folk.ntnu.no/prost/proceedings/ifac11-proceedings/data/html/papers/1535.pdf}.
\bibitem{cv20}
C.~D. Charalambous and J.~H. van Schuppen.
\newblock Characterization of conditional independence and weak realizations of multivariate Gaussian random variables: Applications to networks.
\newblock arXiv:2001.06824, 2020.
\newblock \url{https://arxiv.org/abs/2001.06824}.
\bibitem{dorfler}
F.~D\"orfler and F.~Bullo.
\newblock Kron reduction of graphs with applications to electrical networks.
\newblock \emph{IEEE Transactions on Circuits and Systems I: Regular Papers}, 60(1):150--163, 2013.
\newblock \url{https://doi.org/10.1109/TCSI.2012.2215780}.

\bibitem{jozsa}
M.~J\'ozsa, M.~Petreczky, and M.~K. Camlibel.
\newblock Relationship between Granger noncausality and network graph of state-space representations.
\newblock \emph{IEEE Transactions on Automatic Control}, 64(3):912--927, 2019.
\newblock \url{https://doi.org/10.1109/TAC.2018.2832469}.
\bibitem{conte}
G.~Conte and A.~M. Perdon.
\newblock Robust disturbance decoupling problem for parameter dependent families of linear systems.
\newblock \emph{Automatica}, 29(2):475--478, 1993.
\newblock \url{https://doi.org/10.1016/0005-1098(93)90141-F}.
\bibitem{lpv}
M.~Petreczky, R.~T\'oth, and G.~Merc\`ere.
\newblock Realization theory for LPV state-space representations with affine dependence.
\newblock arXiv:1601.02777v3, 2017.
\newblock \url{https://arxiv.org/abs/1601.02777v3}.

\bibitem{otsuka97}
N.~Otsuka.
\newblock Generalized invariant subspaces and robust disturbance-rejection problems with incomplete-state feedback.
\newblock University of Tsukuba report ISE-TR-97-145, April 10, 1997.
\newblock \url{https://www.cs.tsukuba.ac.jp/internal/techreport/data/ISE-TR-97-145.pdf}.
\bibitem{caines03}
P.~E. Caines, R.~Deardon, and H.~P. Wynn.
\newblock Conditional orthogonality and conditional stochastic realization.
\newblock In \emph{Directions in Mathematical Systems Theory and Optimization}, LNCIS 286, pages 71--84. Springer, 2003.
\newblock \url{https://doi.org/10.1007/3-540-36106-5_6}.
\bibitem{caines07}
P.~E. Caines and H.~P. Wynn.
\newblock An algebraic framework for Bayes nets of time series.
\newblock In \emph{Modeling, Estimation and Control}, LNCIS 364, pages 45--57. Springer, 2007.
\newblock \url{https://doi.org/10.1007/978-3-540-73570-0_5}.
\bibitem{caines09}
P.~E. Caines, R.~Deardon, and H.~P. Wynn.
\newblock Bayes nets of time series: Stochastic realizations and projections.
\newblock In \emph{Optimal Design and Related Areas in Optimization and Statistics}, SOIA 28, pages 155--166. Springer, 2009.
\newblock \url{https://doi.org/10.1007/978-0-387-79936-0_7}.

\bibitem{kempker09}
P.~L. Kempker, A.~C.~M. Ran, and J.~H. van Schuppen.
\newblock Construction of a coordinator for coordinated linear systems.
\newblock In \emph{2009 European Control Conference (ECC)}, 2009.
\newblock \url{https://doi.org/10.23919/ECC.2009.7075189}.
\bibitem{hibi22}
P.~Caines, F.~Mohammadi, E.~S\'aenz-de-Cabez\'on, and H.~Wynn.
\newblock Lattice conditional independence models and Hibi ideals.
\newblock \emph{Transactions of the London Mathematical Society}, 9(1):1--19, 2022.
\newblock \url{https://doi.org/10.1112/tlm3.12041}.
\bibitem{chechik05}
G.~Chechik, A.~Globerson, N.~Tishby, and Y.~Weiss.
Information bottleneck for Gaussian variables.
\emph{Journal of Machine Learning Research}, 6:165--188, 2005.
\url{https://www.jmlr.org/papers/v6/chechik05a.html}.

\bibitem{trentelman86}
H.~L.~Trentelman.
Almost disturbance decoupling with bounded peaking.
\emph{SIAM Journal on Control and Optimization}, 24(6):1150--1176, 1986.
\url{https://doi.org/10.1137/0324070}.

\bibitem{friston2013}
K.~Friston.
\newblock Life as we know it.
\newblock \emph{Journal of the Royal Society Interface}, 10(86):20130475, 2013.
\newblock \url{https://doi.org/10.1098/rsif.2013.0475}.

\bibitem{hirani03}
A.~N. Hirani.
\newblock Discrete Exterior Calculus.
\newblock Ph.D. thesis, California Institute of Technology, 2003.
\newblock \url{https://doi.org/10.7907/ZHY8-V329}.
\newblock \url{https://thesis.caltech.edu/1885/3/thesis_hirani.pdf}.

\bibitem{krs17}
T.~Kahle, J.~Rauh, and S.~Sullivant.
\newblock Algebraic aspects of conditional independence and graphical models.
\newblock arXiv:1705.07411v1, 2017.
\newblock \url{https://arxiv.org/abs/1705.07411v1}.

\bibitem{dhhm24}
M.~Drton, L.~Henckel, B.~Hollering, and P.~Misra.
\newblock Faithlessness in Gaussian graphical models.
\newblock arXiv:2404.05306v2, 2024.
\newblock \url{https://arxiv.org/abs/2404.05306v2}.

\end{thebibliography}
\endgroup
\end{document}